\documentclass[12pt]{amsart}
\usepackage{color}
\usepackage{epsfig}
\usepackage{verbatim}
\usepackage{parskip}
\usepackage{tikz}
\usepackage{algorithm}
\usepackage{algpseudocode}
\usepackage{hyperref}
 \usepackage[normalem]{ulem}
\usepackage{amsmath,amssymb,amsthm}

\newtheorem{theorem}{Theorem}[section]
\newtheorem{lemma}[theorem]{Lemma}

\newtheorem{corollary}[theorem]{Corollary}

\usepackage{tikz}
\usetikzlibrary{positioning}
\usepackage{mathrsfs}

\tikzset{
  vertex/.style={circle, fill=black, inner sep=2.2pt},
  edge/.style={draw=blue!60, line width=0.8pt},
  oval/.style={draw=black!60, line width=0.7pt}
}

\begin{document}

\title {Metric Dimension and Minors of Graphs}
\maketitle

\small

\begin{center}
Nadia Benakli\footnote{Department of Mathematics, 
New York City College of Technology, CUNY,
Brooklyn, NY 11201.
Email: nbenakli@citytech.cuny.edu.}  \qquad
S. R. Kingan\footnote{Department of Mathematics,
Brooklyn College, 2900 Bedford Avenue, Brooklyn, NY 11210,
and CUNY Graduate Center, 365 Fifth Avenue, New
York, NY 10016. 
Email: skingan@brooklyn.cuny.edu. Corresponding Author.} \qquad
David Martinez\footnote{ CUNY Graduate Center, 365 Fifth Avenue, New
York, NY 10016. 
Email: dmartinez@gc.cuny.edu.}  
\end{center}

\begin{abstract}  A {\it locating set} of a connected graph $G$  is a subset of vertices $L$ such that every vertex in $G$ is uniquely determined by its distances to vertices in $L$. The location number $\mu(G)$, also known as the metric dimension, is the size of a smallest locating set. In this paper, we investigate the behavior of the metric dimension under the graph operations of edge-deletion, edge addition, edge-contraction, and vertex split.  We prove that a vertex split increases the metric dimension by at most  $2$ and that this bound is sharp. We also show that edge contraction  can increase the metric dimension by an arbitrarily large amount.  In 2015, Eroh, Feit, Kang, and Yi proved that edge addition has no universal additive upper bound in general. However, we establish sharp bounds for graphs of diameter $2$. Indeed, we show  that the metric dimension changes by at most $1$ in either direction  when an edge is added. On the other hand, we construct a family of  graphs establishing that edge contraction can result in an arbitrarily  large increase in metric dimension even when both the original and resulting graphs have diameter $2$. 
\end{abstract}

\section{\bf Introduction}

Let $G=(V, E)$ be a connected graph. The {\it distance} between a pair of vertices $u$ and $v$, denoted by $d(u,v)$, is defined as the length of a shortest path between $u$ and $v$. A {\it locating set} is a subset of vertices $L=\{l_1, \dots, l_k\}$ such that for every $v\in V(G)$, the ordered list of distances corresponding to an arbitrary ordering of $L$
$$
d(v\mid L)=\left[d(v,l_1),\, d(v,l_2),\, \dots,\, d(v,l_k)\right]
$$
uniquely determines $v$. This ordered list may be viewed as a vector in $\mathbb R^k$  and its entries are referred to as coordinates.  
A locating set of minimum size is called a {\it minimum locating set}, and the size of a minimum locating set, denoted by $\mu(G)$, is called the {\it location number}  or the {\it metric dimension}.  We think of a locating set as a set of lights placed on certain vertices that flow along the edges of the graph and illuminate all the other vertices by assigning them unique vectors.

This concept can be traced back to a 1975 paper by Slater \cite{Slater1975} and a 1976 paper by Harary and Melter \cite{HararyMelter1976}. Slater defined a locating set as a subset of vertices $L$ such that no two vertices have the same distances to all vertices of $L$.  A locating set is called a set of ``landmarks'' in \cite{Khuller1996},  and a ``resolving set'' in \cite{Chartrand2000}. A minimum  locating set is called a ``reference set'' in \cite{Slater1975}, a  basis in  \cite{Kaba2000}, a ``metric basis'' in \cite{HararyMelter1976}, and a ``metric generator'' in \cite{Sebo2004}.  The location number is called the ``metric dimension'' in \cite{HararyMelter1976} and  the ``rigidity number'' in \cite{Kaba2000}.   Following the notation of Bailey and Cameron \cite{BaileyCameron2011},
 the size of a minimum locating set, denoted by $\mu(G)$, is called the {\it location number}  or the {\it metric dimension}. Our preferred term for this invariant   is {\it location number}  since the invariant is defined by choosing vertices that {\it locate} or {\it distinguish} all the other vertices by their distance vectors. However, we acknowledge that the more popular term is ``metric dimension,'' so we call it metric dimension.  

The metric dimension  has  interesting structural and algorithmic aspects, and many useful  applications.  It has connections with robot navigation, chemical graph theory, biological modeling, and other distance-based identification problems. See  \cite{Tillquist2023} for a survey and numerous applications.  In 1996, Khuller, Raghavachari, and  Rosenfeld proved that determining the metric dimension  of a graph is an $NP$-complete problem \cite{Khuller1996}. In 2017, Diaz, Pottonen, Serna, and van Leeuwen proved that it is also $NP$-complete for planar graphs \cite{Diaz2017}.

Graphs considered in this paper are allowed to have loops and parallel edges and a  graph without  loops or parallel edges is called a {\it simple graph}. Let $G$ be a connected graph and let $si(G)$ denote the graph obtained by replacing each set of parallel edges in $G$ by a single edge and discarding loops. We refer to $si(G)$ as the {\it simplification} of $G$. For every pair of vertices $x, y\in  V(G)$, $d_G(x, y)=d_{si(G)}(x, y)$, and consequently $\mu(G)=\mu(si(G))$. Previous results on metric dimension are for simple graphs; however, the presence of loops and parallel edges does not alter the value of this invariant.  

To delete an edge $e$ in a graph $G$,  remove $e$ and keep its end vertices intact. The resulting graph, denoted by $G\backslash e$, is called an {\it edge-deletion}.   In the context of edge-deletion, the deleted edge should not be in any parallel class of edges.  To contract an edge $e$ with end vertices $v_1$ and $v_2$,  collapse the edge by identifying $v_1$ and $v_2$ as a single vertex. The resulting graph, denoted by $G/e$, is called an {\it edge-contraction}. We say a graph $H$ is a {\it minor} of a graph $G$, if $H$ can be obtained from $G$ by deleting edges (and any resulting isolated vertices) or contracting edges.  If $G$ is simple, then $G\backslash e$ is simple, whereas $G/e$ is not necessarily simple.

A graph $G$ with an edge $e$ added between non-adjacent vertices is denoted by $G+e$ and called an {\it edge addition} of $G$. Observe that adding an edge between a specific pair of non-adjacent vertices gives precisely one graph, and that if $G$ is connected, then $G+e$ remains connected.

In 2015,   Eroh, Feit, Kang, and Yi established the existence of a universal upper bound for $\mu(G\backslash e)$ in terms of $\mu(G)$ (\cite{ErohFeitKangYi2015}, Theorem 3.2). Furthermore, they exhibited a graph for which equality holds (\cite{ErohFeitKangYi2015}, Example 3.3), so this bound cannot be improved in general. 

\begin{theorem} { \label{edgedeletion-ub}} \cite{ErohFeitKangYi2015}
Let  $G$ be a connected simple graph and let  $e$ be an edge in $G$ so that $G\backslash e$ is connected. Then $\mu(G\backslash e)  \le  \mu(G)+2$. Moreover, this bound is sharp.
\end{theorem}
 
Theorem \ref{edgedeletion-ub} gives a universal lower bound for edge addition since edge-deletion and edge addition are inverse operations. 

\begin{corollary} {\label{edgeaddition-lb}}  \cite{ErohFeitKangYi2015}
Let $G$ be a connected simple graph. Then $\mu(G+e)  \ge \mu(G)-2$. Moreover, this bound is sharp.
\end{corollary}

In 2022, Mashkaria, \'Odor, and Thiran \cite[Claims~4--5 and Figure~2]{MashkariaOdorThiran2022} constructed a family of diameter-$5$ graphs $D_k$ for which $\mu(D_k\backslash e)\leq k+1$ and $\mu(D_k)\geq 2^k-2$, showing that adding a single edge can cause an exponential increase in metric dimension. 
 
In this paper, we show that the metric dimension is stable under edge contraction in a one-sided sense. Contracting an edge can alter a graph locally. When two vertices merge, distances may shrink, and the metric structure of the graph can change in a non-trivial way. Since the metric dimension is defined entirely in terms of distance, it is not obvious, {\it a priori}, that it should remain controlled under this operation. Nevertheless, we prove that contracting an edge can decrease the metric dimension by at most two. Equivalently, if a graph $H$ is obtained from a connected graph $G$ by a vertex split, then the metric dimension can increase by at most $2$. Both bounds are sharp.  We also give an example to show that contracting a single edge can cause an exponential rise in metric dimension.

A connected graph with at least two vertices has diameter 1 if and only if its simplification is complete. As such, diameter $2$ is the first non-trivial graph diameter. Nevertheless, such graphs are important because Moon and Moser proved that asymptotically almost all labeled graphs have diameter $2$ \cite{MoonMoser1966}. See also \cite{BlassHarary1979} and \cite[Section~4] {KleeLarman1981}.   Although edge addition has no universal additive upper bound for arbitrary graphs, we give a sharp additive upper bound for the class of graphs with diameter $2$.  Finally, we give an example to show that diameter 2 graphs are not well behaved with regard to the contraction operation.  
 
The terminology used in this paper follows \cite{Kingan2022} for the most part.  Section 2 summarizes previously known results bounding the metric dimension of edge-deletions.  
Section 3 provides a rigorous definition of the vertex split operation and explains how it is the inverse of the edge-contraction operation. Section  4 has all the new results   on edge contraction and vertex splits. Section 5 has results on diameter 2 graphs.

\bigskip

\section {\bf Preliminaries: Edge deletions and edge additions}

We begin by slightly extending Theorem \ref{edgedeletion-ub}.  First, however, we state a useful well-known result that appears in \cite{2010Hernando}.  Let $G$ be a connected simple graph. The {\it neighborhood} of a vertex $v$, denoted by $N(v)$, is the set of all vertices adjacent to $v$. The definition of neighborhood ignores loops and parallel edges. Two distinct vertices $u, v$ of $G$ are called {\it twins} if $N(u)-\{v\}=N(v)-\{u\}$. A {\it twin class} is a maximal set $C\subseteq V(G)$ with $|C|\geq 2$ such that every two distinct vertices of $C$ are twins.. If $G$ has loops or parallel edges, then it suffices to consider $si(G)$ since the neighborhood of a vertex in $G$ and $si(G)$ are the same, and two distinct vertices  are twins in $G$ if and only if they are twins in $si(G)$. 
 
\begin{lemma}\label{twins} Let $G$ be a connected graph and $C$ be a twin class. Then any locating set of $G$   contains at least $|C|-1$ vertices of $C$.
\end{lemma}
 
\begin{proof} Suppose there is a  locating set $L$ that omits two distinct
vertices $u,v\in C$. Then since $u$ and $v$ are twins,   the transposition that interchanges $u$ and $v$ and fixes every other vertex is an automorphism of $si(G)$. Hence $d(u,w)=d(v,w)$ for every $w\in V(G)-\{u,v\}$.  Consequently, every vertex of $L$ has the same distance to $u$ as to $v$; a contradiction. Therefore $L$ omits at most one vertex of $C$.
\end{proof}

\begin{theorem}\label{deletionminor}
Let $G$ be a connected simple graph. If $G\backslash \{e_1, \dots , e_t\}$ is obtained from $G$ by performing $t$ edge-deletions,  where each intermediate graph remains connected, then
$$\mu(G\backslash \{e_1, \dots , e_t\})\le \mu(G)+2t.$$
Moreover, this bound is sharp.
\end{theorem}

\begin{proof} The bound follows from repeated application of Theorem \ref{edgedeletion-ub}.    
 To see that the bound is sharp,  first consider the graphs $H$ and $H\backslash e$ shown in Figure \ref{fig1}. The graph $H$ on the left has two twin classes each consisting of two vertices.   Lemma \ref{twins} implies that at least one vertex from each twin class must be in every locating set. Therefore $\mu(H)\ge 2$. Since the star-shaped vertices in $H$ form a minimum locating set, $\mu(H)= 2$.  Now consider $H\backslash e$, shown on the right in Figure \ref{fig1}. It has two twin classes, each with three vertices. Lemma \ref{twins} implies that $\mu(H\backslash e)\ge 4$. Since the 4 star-shaped vertices distinguish all the vertices, $\mu(H\backslash e)= 4$.
 
\begin{figure}[h]
\centering
\includegraphics[width=5.5in]{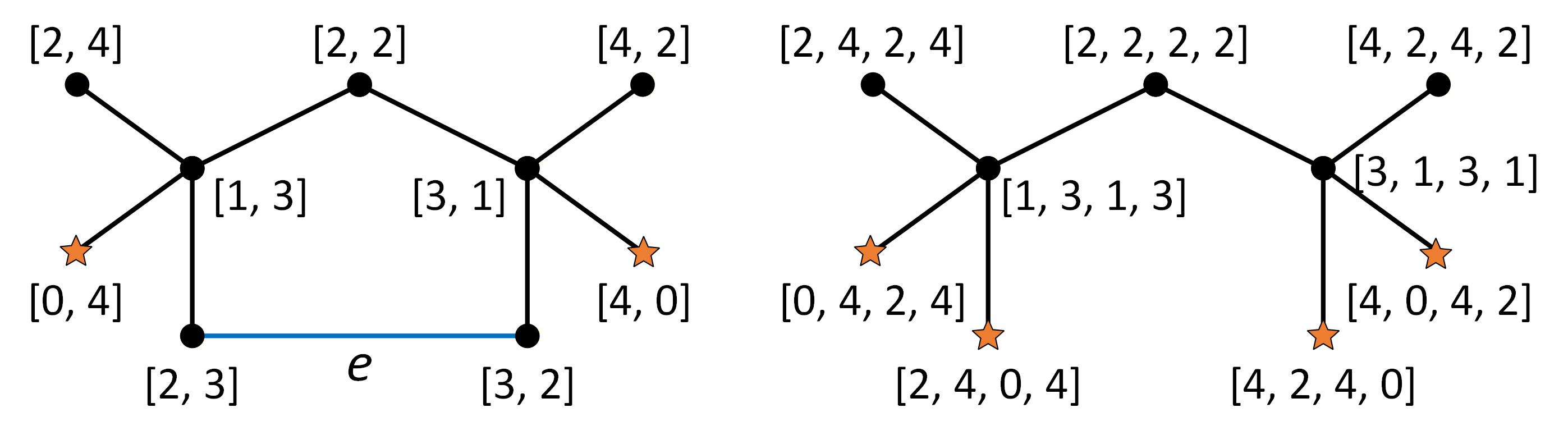}
\caption{The graphs $H$ and $H\backslash e$ from Theorem \ref{deletionminor}.  }
\label{fig1}
\end{figure}

The graph $H_t$, shown on the left in Figure \ref{fig2}, is obtained by joining $t$ copies of $H$ by  edges $y_{i-1} y_i$, where $i\in \{2,\dots, t\}$.  Observe that each copy of $H$ contributes at least $2$ vertices to every  locating set of $H_t$: a leaf vertex adjacent to $x_i$ and a leaf vertex adjacent to $y_i$, since each is in a twin class. These twin classes remain
twin classes in $H_t$, since the edges linking the $t$ copies of $H$ are incident only with the vertices $y_i$ and do not change the neighborhoods of the leaves. Lemma \ref{twins} implies that $\mu(H_t)\ge 2t$. 
 
Let $L$ be the set of all star-shaped vertices in \(H_t\). Since the linking edges meet the $i$-th copy only at $y_i$, distances from vertices in a fixed copy to the star-shaped vertices in that copy are unchanged. So vertices within each copy are distinguished as in Figure \ref{fig1}. 

Next, suppose  vertex $p$ lies in the $i$-th copy of $H$  and vertex $q$ lies in the $j$-th copy of $H$ where $j>i$. Suppose, if possible, the star-shaped leaves adjacent to $y_i$ and $y_j$ give the same distances, that is $d(p, v_i)=d(q, v_i)$ and $d(q, v_j)=d(p, v_j).$ Then for $v_i$, we get
\begin{align*}
d(v_i, p)&=d(v_i, y_i)+d(p, y_i)\\
& =d(v_i, y_i)+d(y_i, y_j)+d(q, y_j)
\end{align*}
which gives $$d(p,y_i)=d(q,y_j)+(j-i).$$ 
Doing the same for $v_j$ gives $$d(q,y_j)=d(p,y_i)+(j-i),$$ therefore 
\begin{align*}d(p,y_i)&=d(p,y_i)+(j-i) +(j-i)\\
&=d(p, y_i)+2(j-i)
\end{align*}
which is impossible. Hence $L$ is a  locating set for  $H_t$, and since $|L|=2t$,  $\mu(H_t)= 2t$.

Similarly, the star-shaped vertices in $H_t\backslash \{e_1, \dots , e_t\}$ form a minimum locating set and  $\mu(H_t\backslash \{e_1, \dots , e_t\})=4t$.  Thus  
$\mu(H_t\backslash \{e_1,\dots,e_t\})=\mu(H_t)+2t.$ 
\end{proof}
 
\begin{figure}[h]
\centering
\includegraphics[width=3in]{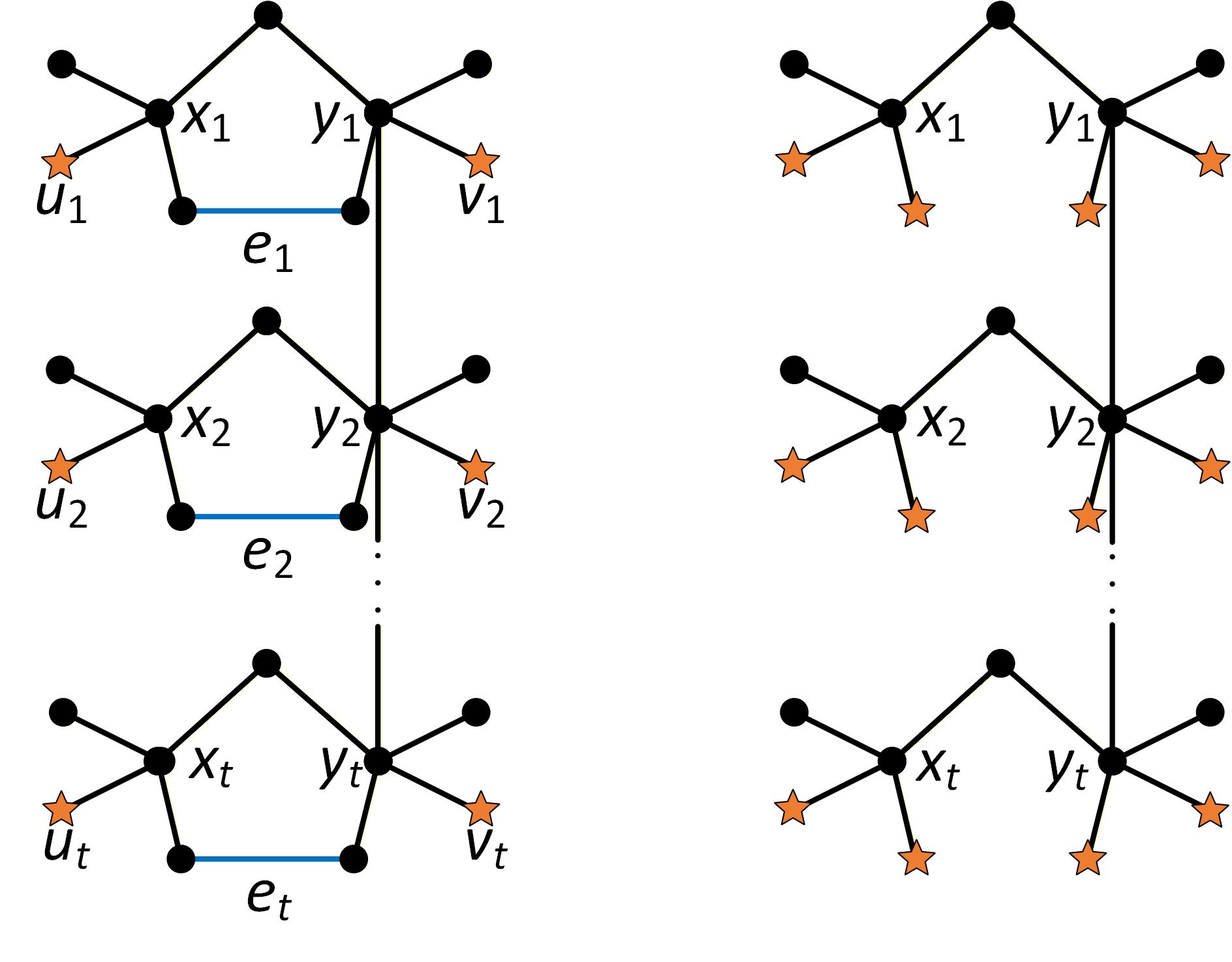}
\caption{The graphs $H_t$ and  $ H_t\backslash \{e_1, \dots , e_t\}$ that show  the bound in Theorem \ref{deletionminor} is sharp. }
\label{fig2}
\end{figure}

Theorem \ref{deletionminor}  indicates that local changes in the geometry of the graph caused by deleting edges do not cause uncontrolled growth in the metric dimension. 
 
Note that  Corollary \ref{edgeaddition-lb} can also be repeatedly applied. If $G+\{e_1, \dots , e_t\}$  is obtained from $G$ by performing $t$ edge additions, then
$$\mu(G+\{e_1, \dots , e_t\})\ge \mu(G)-2t.$$  
Moreover, this bound is also sharp as indicated by the example in Figure \ref{fig2}. However, this lower bound for edge additions can become trivial on account of the subtraction.

%%%%%%%%%%%%%%%%%%%%%%%%%%

\section{\bf Edge contraction and vertex splits}

\begin{figure}[h]
\centering
\includegraphics[width=2.2in]{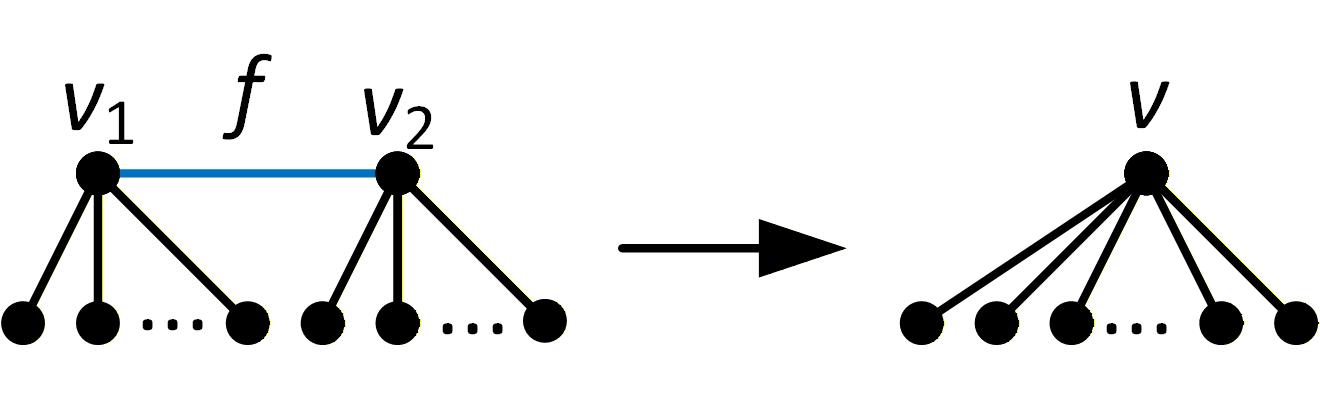}
\caption{Contracting an edge. \label{edgecontraction}}
\end{figure}

Let $G$ be a connected loopless graph.  Recall from Section 1 that an edge contraction $G/f$ where $f$ has end vertices $v_1$ and $v_2$, is obtained by collapsing edge $f$ and identifying vertices $v_1$ and $v_2$ as one vertex $v$. Figure \ref{edgecontraction} illustrates the edge-contraction operation.   

A cycle of length $3$ is called a {\it triangle}. If an edge $f=v_1v_2$ lies in a triangle, that is, if $v_1$ and $v_2$ have a common neighbor $w$, then contracting $f$ creates parallel copies of the edge $vw$, arising from the original edges $v_1w$ and $v_2w$.   Since  parallel edges do not alter the metric dimension, the bounds remain the same. Note that, if edge $f$ is a member of a parallel class of edges, then $G/f$ turns the other edges in the parallel class into loops, which may be discarded.

 Let $v \in V(G)$ and let $N_G(v)$ denote the set of vertices adjacent to $v$. We call $N_G(v)$ the {\it neighborhood} of $v$. Let $\delta_G(v)$ denote the multiset of edges incident to $v$. Observe that parallel edges appear with their multiplicity.  We will refer to the edges in $\delta_G(v)$ as those incident to $v$, with parallel edges counted according to their multiplicities.

Choose a partition of the multiset $\delta_G(v)$ into two disjoint sub-multisets.  
$$\delta_G(v)=X_1 \cup X_2,$$ where $X_1$ or $X_2$ may be empty. The graph obtained by {\it splitting} vertex $v$  with respect to $(X_1, X_2)$ is formed as follows: 
\begin{enumerate}
\item Delete $v$ and all edges in $\delta_G(v)$;
\item Add two new vertices $v_1$ and $v_2$ and a new edge $f=v_1v_2$; and 
\item For each edge $e\in X_i$  whose other end point is $w$, add edge $v_iw$.
\end{enumerate}

%Note that, multiplicity of edges is preserved as the  edges in $\delta_G(v)$ are assigned to $v_1$ and $v_2$.
 We call the resulting graph a {\it vertex split} and denote it by $G\circ f$ to emphasize the formation of the new edge $f$.
Observe that $$V(G\circ f) = \bigl(V(G)-\{v\}\bigr) \cup \{v_1, v_2\}$$
and
$E(G\circ f)$ is obtained from  $E(G)- \delta_G(v)$ by adding edge $f$ and replacing each edge $e=vw$ in $X_i$ by edge $v_iw$. In this definition,  either $X_1$ or $X_2$ may be empty.  If both are empty, then $v$ is isolated in $G$. Since $G$ is connected, this can only happen when $G=K_1$. 

\begin{figure}[h]
\centering
\includegraphics[width=2.1in]{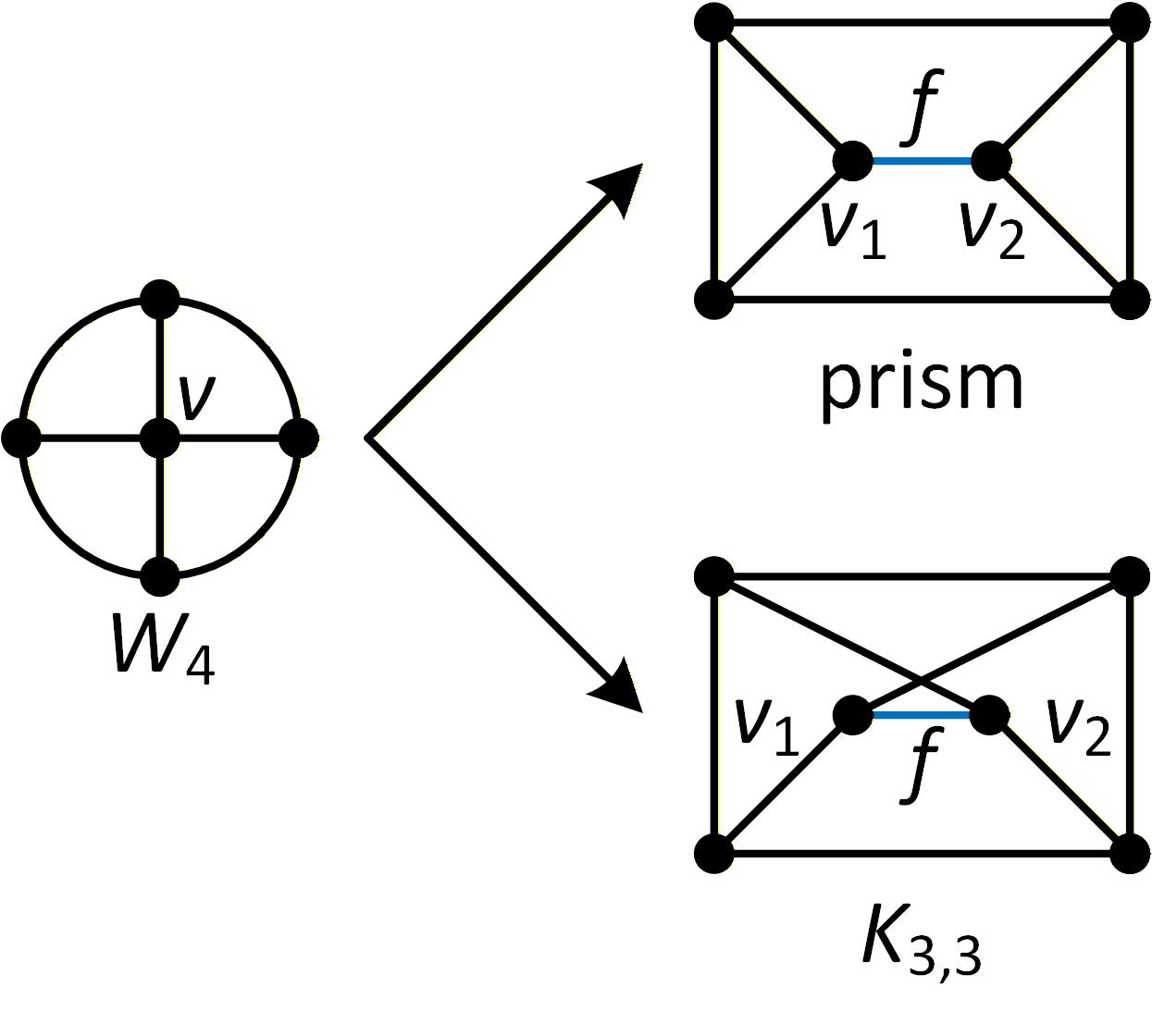}
\caption{Non-isomorphic vertex splits of $W_4$. }
\label{vertexsplit-1}
\end{figure}

 Figure \ref{vertexsplit-1} illustrates the vertex split operation on the center vertex $v$ of $W_4$. Observe that we get two non-isomorphic vertex splits based on edges assigned to  $v_1$ and $v_2$.
Unlike an edge addition, which gives precisely one graph, splitting a vertex can give several non-isomorphic graphs depending on the assignment of edges incident to $v_1$ and $v_2$.  

\begin{figure}[h]
\centering
\includegraphics[width=2.1in]{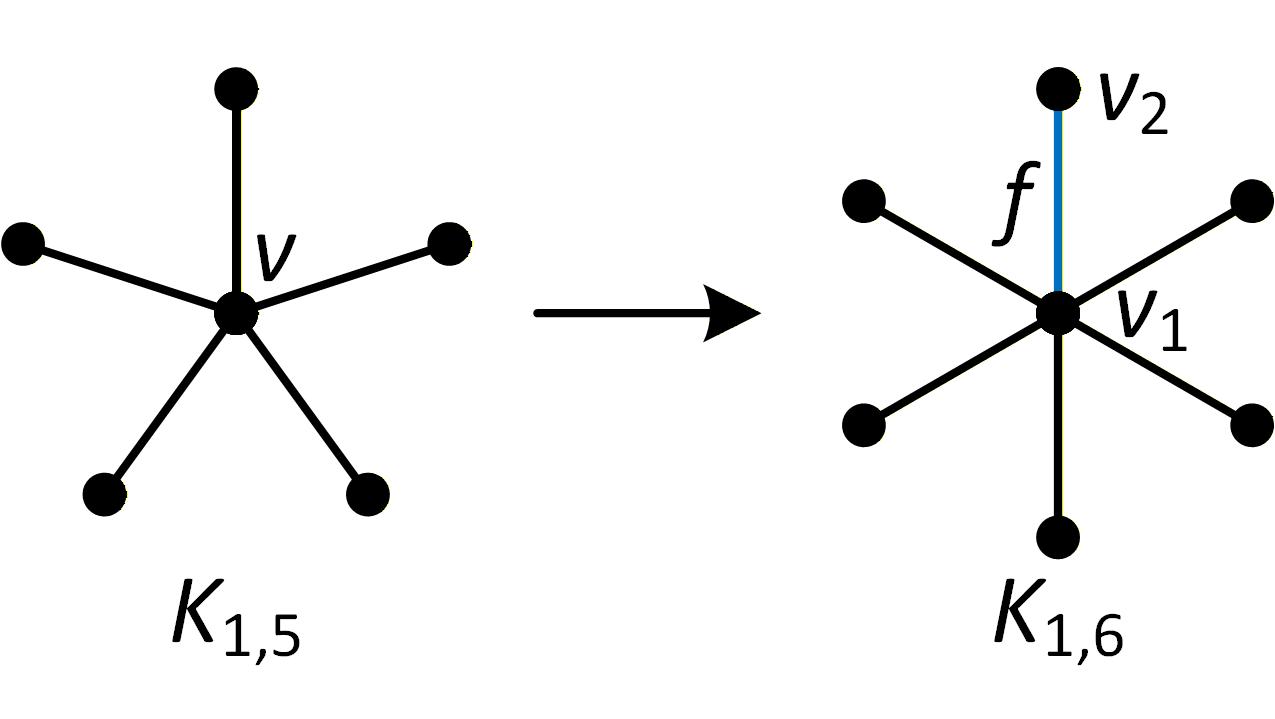}
\caption{$K_{1, 6}$ is a vertex split of $K_{1, 5}$. }
\label{vertexsplit-2}
\end{figure}

Note that the definition of vertex split allows for one of the new vertices formed to have just one neighbor, as shown in Figure \ref{vertexsplit-2}.

\begin{figure}[h]
\centering
\includegraphics[width=3.1in]{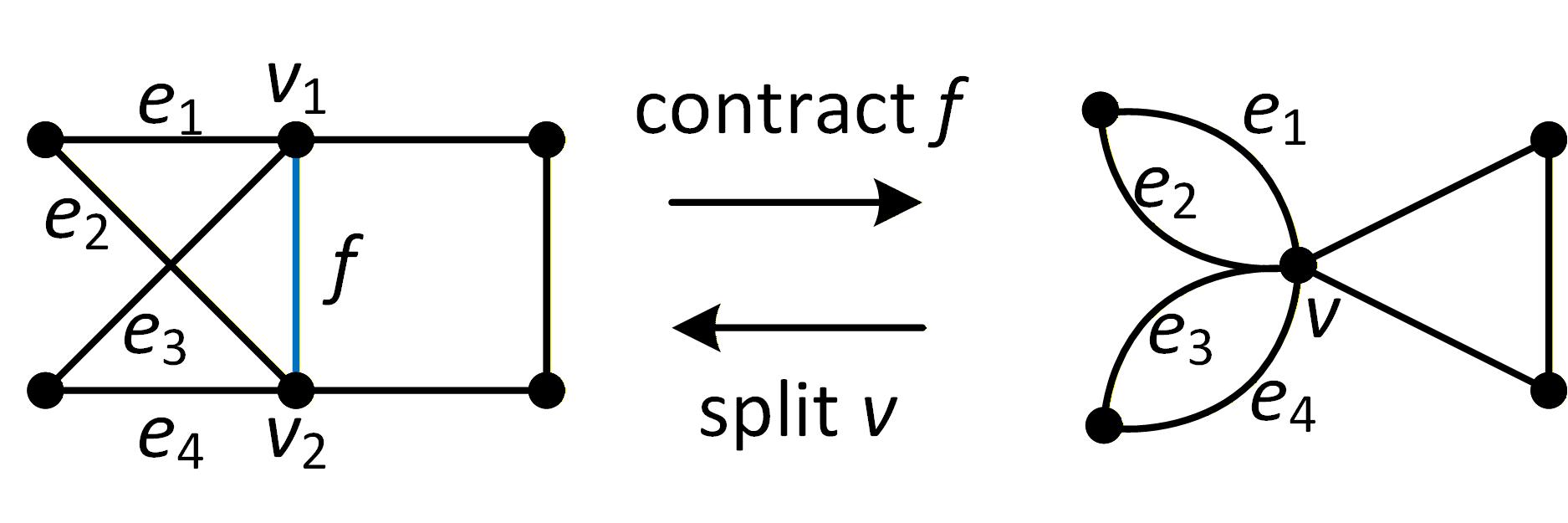}
\caption{Contraction and vertex splits as inverse operations. }
\label{multigraph}
\end{figure}

The vertex split operation is the inverse of edge contraction. If we contract edge
$f=v_1v_2$ in $G\circ f$ and denote the resulting vertex by $v$, then every edge
incident with $v_1$ or $v_2$, other than $f$, becomes incident with $v$.  Moreover, as shown in Figure \ref{multigraph}, if $f$ lies in one or more
triangles of $G\circ f$, then contracting $f$ creates parallel edges  in $(G\circ f)/f$, namely those corresponding to common neighbors of $v_1$ and $v_2$.
So the original multiset 
$\delta_G(v)=X_1\cup X_2$ is recovered. Therefore
$$(G\circ f)/f \cong G.$$
Conversely, let $f=v_1v_2$ be an edge of a connected
loopless graph $G$, and suppose $f$ does not
belong to a parallel class. Let $v$ denote the vertex
of $G/f$ obtained by contracting $f$. Then $G$ is obtained from
$G/f$ by splitting the vertex $v$ using the partition $\delta_{G/f}(v)=X_1\cup X_2,$
where for $i\in \{1, 2\}$, $X_i$ consists of those edges of $\delta_{G/f}(v)$ arising from edges of $G$ incident with $v_i$, other han $f$. Under this vertex split, common neighbors of $v_1$ and $v_2$ in $G$
correspond to parallel edges incident with $v$ in $G/f$. Therefore
$$(G/f)\circ f \cong G.$$

Lastly, if $G$ is a simple graph, then there is a natural bijection between $\delta_G(v)$ and
$N_G(v)$, namely $vw \longleftrightarrow w,$ since in a simple graph each neighbor $w$ of $v$ is joined to $v$ by a unique edge.
Thus specifying a partition $(X_1, X_2)$ of $\delta_G(v)$ is equivalent to specifying a
partition of $N_G(v)$ into two disjoint (possibly empty) sets $N_1$ and $N_2$ such that
$N_G(v)=N_1\cup N_2,$
where for $i\in \{1, 2\}$, 
$$X_i=\{vw: w\in N_i\}.$$
The graph $G\circ f$ obtained by splitting $v$ with respect to $(N_1, N_2)$ is the graph
obtained from $G$ by replacing $v$ with two distinct vertices $v_1$ and $v_2$, adding a
new edge $f=v_1v_2$, and joining $v_i$ to every vertex of $N_i$. In this
case,
$$E(G\circ f)=\bigl(E(G)-\delta_G(v)\bigr)\cup \{v_1w:w\in N_1\}\cup \{v_2w:w\in N_2\}\cup \{f\}.$$

The vertex split operation is considerably more intricate than edge addition. Nevertheless, for  brevity, we  summarize it as follows: $G\circ f$ is obtained by replacing $v$ with $v_1$ and $v_2$, introducing a new edge $f=v_1v_2$, and assigning the edges originally incident to $v$ to $v_1$ or $v_2$, but not both.

 \bigskip
 
%%%%%%%%%%%%%%%%%%%%%%%%%%%%%%%%%%%%%%%%%%%%%%%%%%%% 
 
\section{\bf New results on contractions and vertex splits}

In this section, we will establish bounds for edge-contractions and vertex splits that are analogous to those for edge-deletions and edge additions. Note that, if $G$ is a planar graph, then $G\backslash e \cong (G^*/e)^*$, where $G^*$ denotes the geometric dual of $G$. However, the stated deletion–contraction duality applies to plane graphs. Our results hold for all graphs.  
 
\subsection {Universal upper bound for metric dimension of a  vertex split}
\begin{theorem}\label{vertexsplit-ub}
Let $G$ be a connected loopless graph, let $v\in V(G)$, and let $\delta_G(v)$ denote the multiset of edges incident with $v$. Let $\delta_G(v)=X_1\cup X_2$ be a partition into two  sub-multisets,
and let $G\circ f$ be the graph obtained by splitting $v$ into two vertices $v_1,v_2$ with respect to
$(X_1, X_2)$.
Then $$\mu(G\circ f)\le \mu(G)+2.$$ Moreover,  if $v$ belongs to some minimum locating set of $G$, then
$$\mu(G\circ f)\le \mu(G)+1.$$ These bounds are sharp.
\end{theorem}
 
\begin{figure}[h]
\centering
\includegraphics[width=2.3in]{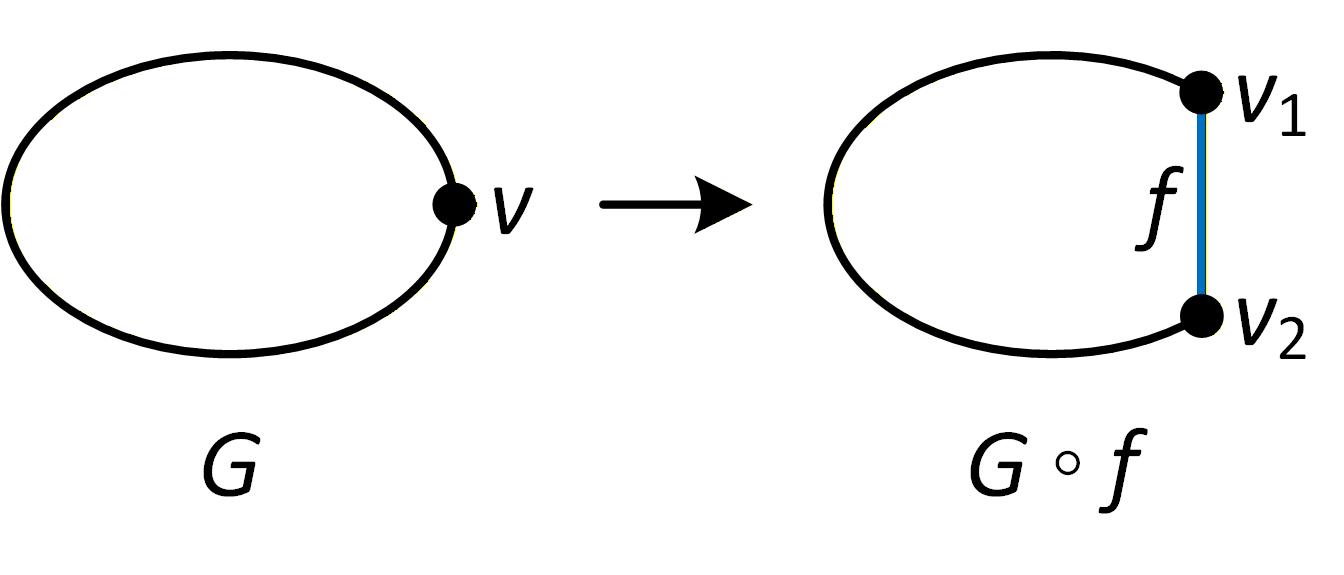}
\caption{Diagram for Theorem \ref{vertexsplit-ub}.}
\label{vertexsplit}
\end{figure}

\begin{figure}[h]
\centering
\includegraphics[width=4.4in]{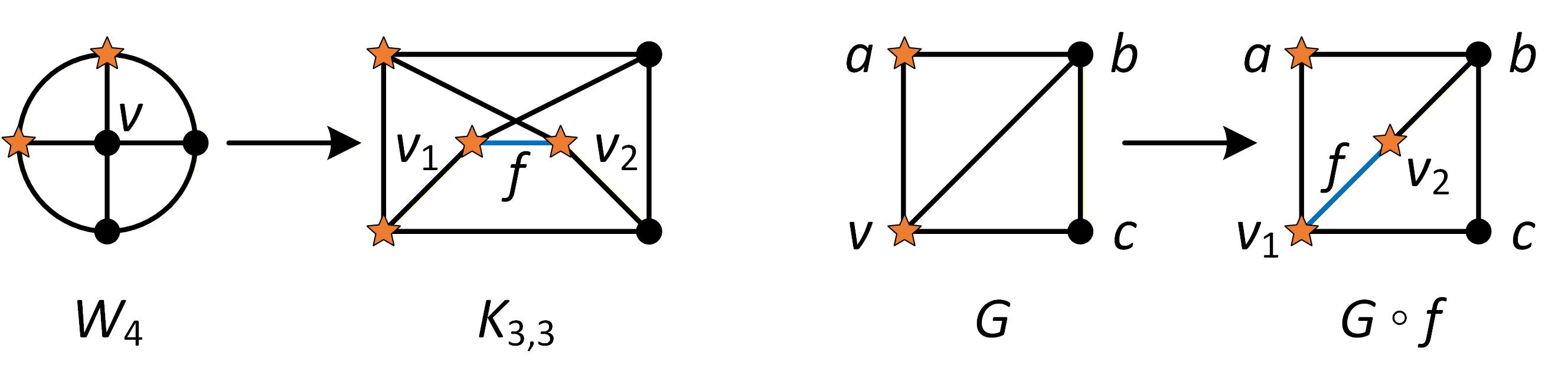}
\caption{ Examples to show that the bounds in Theorem \ref{vertexsplit-ub} are sharp. }
\label{fig8}
\end{figure}

\begin{proof}   
Let $L$ be a minimum locating set of $G$ and set
$$L'=(L\setminus\{v\})\cup\{v_1,v_2\}.$$
Denote $G\circ f$ by $H$. There is a natural projection $\pi:V(H)\to V(G)$ defined by $\pi(v_1)=\pi(v_2)=v$ and $\pi(w)=w$ for all other vertices. We identify the common vertices of $G$ and $H$ by the same symbols. For any $a,b\in V(H)\setminus\{v_1,v_2\}$, the distance in $G$ satisfies
$$d_G(a,b)=\min\{d_H(a,b),\ d_H(a,v_1)+d_H(b,v_2), d_H(a,v_2)+d_H(b,v_1)\}.$$
Also, for every $a\in V(H)-\{v_1,v_2\}$,
$$d_G(a,v)=\min\{d_H(a,v_1),d_H(a,v_2)\}.$$
We show that $L'$ is a locating set of $H$. Any pair containing a vertex of $L'$ is distinguished by that vertex. It therefore suffices to consider distinct $a,b\in V(H)\setminus L'$. These are also vertices of $G\setminus L$. Since $L$ locates $G$, there is $w\in L$ such that $d_G(a,w)\neq d_G(b,w)$. We distinguish two cases.

{\bf Case 1: $w=v$.} Then 
$\min\{d_H(a,v_1),d_H(a,v_2)\}\neq   \min\{d_H(b,v_1),d_H(b,v_2)\}.$
Consequently, at least one of $v_1,v_2$ distinguishes $a$ and $b$ in $H$, and this vertex belongs to $L'$.

{\bf Case 2: $w\neq v$.} Suppose for a contradiction that none of $w,v_1,v_2$ distinguishes $a$ and $b$ in $H$. Then $d_H(a,w)=d_H(b,w)$ and for $i\in \{1, 2\}$, $d_H(a,v_i) =d_H(b,v_i)$.
Applying the preceding distance identity to $d_G(a,w)$ and $d_G(b,w)$, the three entries in the two minima are equal term by term. Therefore $d_G(a,w)=d_G(b,w)$, contradicting our choice of $w$.

Thus $L'$ locates $H$, and
$$\mu(G\circ f)\leq |L'|\leq |L|+2=\mu (G)+2.$$
If $v\in L$, then $|L'|=|L|+1$, yielding
$$\mu (G\circ f)\leq \mu(G)+1.$$
 
Finally, these bounds are sharp as shown by the graphs in Figure \ref{fig8}, where the star-shaped vertices form  minimum locating sets.  Observe that $K_{3,3}$ is a vertex split of $W_4$ and $G\circ f \cong K_{2, 3}$. It is straightforward to check that 
$$\mu(W_4)=2 \qquad \text{and} \qquad \mu(K_{3,3})=4,$$
and
$$\mu(G)=2 \qquad \text{and} \qquad \mu(G\circ f)=3.$$
\end{proof}
 
  The proof of  Theorem \ref{vertexsplit-ub} is constructive in nature and establishes a stronger fact than what is stated in the theorem.  If $L$ is any locating set of $G$,  not necessarily a minimum locating set, then
$$L'= (L-\{v\})\cup\{v_1,v_2\}$$
is a locating set of $G\circ f$.
In particular 
\begin{itemize}
\item If $v\notin L$, then
      $L' $ has size $ |L|+2$; and
\item If $v\in L$, then
      $L'$ has size $|L|+1$.
\end{itemize}
  Thus a locating set of $G$ can be transformed into a locating set of a vertex split of $G$.  What it does  not do is certify that the constructed set is minimum.
\bigskip
%%%%%%%%%%%%%%%%%%%%%%%%%%%%%%%%%%%%%%%%%%%

 \subsection {Universal lower bound for metric dimension of an edge-contraction}
$ $

The next result establishes a lower bound for the metric dimension of an edge-contraction. We present it as a corollary of Theorem \ref{vertexsplit-ub}.

\begin{corollary}\label{contraction-lb}
Let $G$ be a connected simple graph and let $f=v_1v_2$ be an edge in $G$.
Let $G/f$ denote the graph obtained by contracting $f$ and deleting any loops created by the contraction.
Then
$$\mu(G/f)\ge \mu(G)-2.$$
\end{corollary}

\begin{proof}
Let $H=G/f$, and let $v$ be the vertex of $H$ obtained by identifying $v_1$ and $v_2$.
Consider the multiset $\delta_H(v)$ of edges incident with $v$ in $H$.
Each edge in $\delta_H(v)$ is an edge of $G$ incident with $v_1$ or $v_2$, and if $v_1$ and $v_2$ have a common neighbor $w$, then $\delta_H(v)$ contains two copies of the same edge $vw$.

Partition $\delta_H(v)$ into two sub-multisets $X_1\cup X_2$ where for $i\in \{1, 2\}$, the multiset $X_i$ consists of those edges of $\delta_H(v)$ that arise from edges of $G$ incident with $v_i$. Then split $v$ in $H$ with respect to $(X_1, X_2)$, producing $H\circ f$ with new edge $f=v_1v_2$.
By construction, $H\circ f$ is isomorphic to $si(G)$. Since parallel edges do not affect distances, $\mu(si(G))=\mu(G)$. Thus
$\mu(G)=\mu(H\circ f).$ Applying Theorem~\ref{vertexsplit-ub} to $H\circ f$ gives
\begin{align*}
\mu(H\circ f) &\le \mu(H)+2 \\
\mu(G) &\le \mu(G/f)+2 \\
 \mu(G/f) &\ge \mu(G)-2.
\end{align*}
\end{proof}

 %%%%%%%%%%%%%%%%%%%%%%%%%%%%%%%%%%%%%%%%%%%%%%%%%%
  
\subsection{Bounded growth theorem} 

\begin{theorem}\label{contractionminor}
Let $G$ be a connected simple graph. If $H$ is obtained from $G$ by performing
$t$ vertex splits, then
$$\mu(H)\le \mu(G)+2t.$$
Moreover, this bound is sharp.
\end{theorem}

\begin{proof} The bound follows from repeated application of Theorem \ref{vertexsplit-ub}. 
Since each vertex split increases the metric dimension by at most $2$, after
$t$ vertex splits we have
$$\mu(H)\le \mu(G)+2t.$$
To see that  this bound is sharp, first consider the graphs $J$ and $J/f$ shown  in Figure \ref{fig9}.  The graph $J$ on the left has three twin classes: $\{u_1, u_2, u_3\}$, $\{v_1, v_2\}$, and $\{w_1, w_2\}$. Lemma \ref{twins} implies that the twin class of size 3 contributes 2 vertices to every locating set and each of the two twin classes of size 2  contributes 1 vertex to every locating set.  Observe that the star-shaped vertices in $J$ distinguish all the vertices in $J$. Therefore $\mu(J)= 4$.  Similarly, $J/f$ has two twin classes: $\{p_1, p_2\}$ and $\{q_1, q_2\}$. So at least one vertex from each twin class must be in every locating set,  and since the 2 star-shaped vertices distinguish all the vertices in $J/f$,  $\mu(J/f)= 2$.

\begin{figure}[h]
\centering
\includegraphics[width=5.9in]{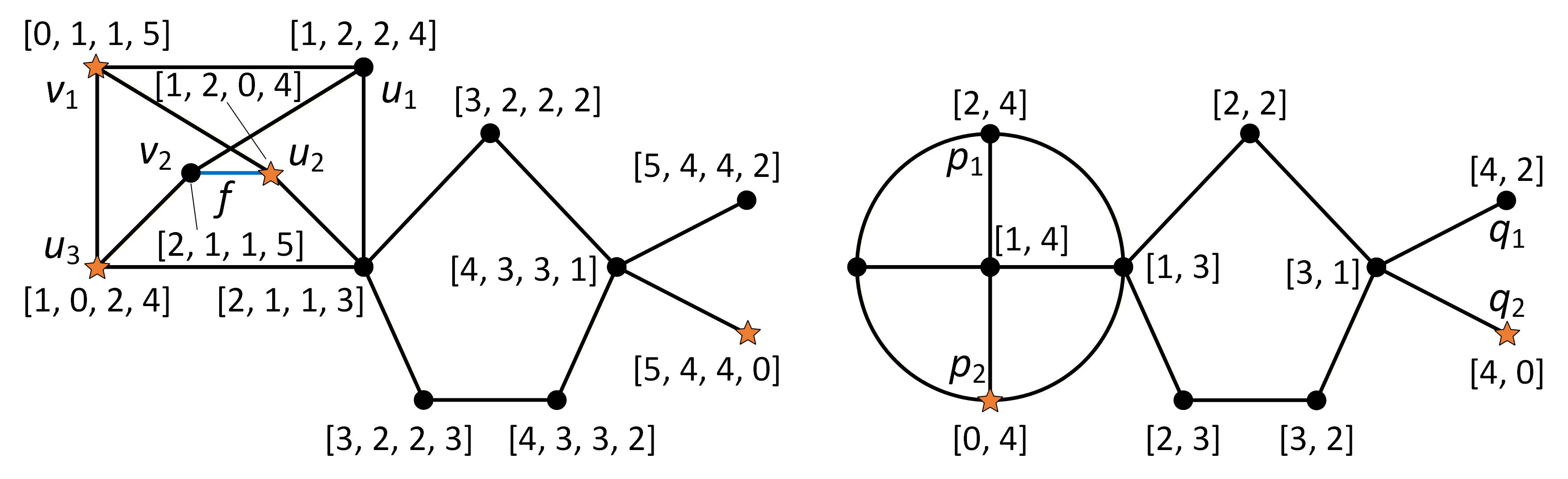}
\caption{The graphs $J$  and $J/f$ from Theorem   \ref{contractionminor}.  }
\label{fig9}
\end{figure}

 The graphs $J_t$ and $J_t/\{f_1,\dots,f_t\}$, shown in Figure \ref{fig10}, are obtained by joining $t$ copies of $J$ and $J/f$, respectively, by edges $x_{i-1}x_i$ where $i=2,\dots,t$.  Observe that in $J_t$, the edges linking the $t$ copies of $J$ do not alter the neighborhoods of the twin classes in any specific copy of $J$. So by Lemma \ref{twins} each copy of $J$ contributes at least 4 vertices to every locating set of $J_t$.   Since vertices in each copy of $J$ are already distinguished by the star-shaped vertices in that copy, by the same argument as in Theorem \ref{deletionminor}, no additional locating vertices are required for $J_t$. Therefore $\mu(J_t)=4t$. By a similar argument, $\mu(J_t/\{f_1,\dots,f_t\})=2t.$ Hence  $\mu(J_t)=   \mu(J_t/\{f_1,\dots,f_t\})+2t.$
\end{proof}

\begin{figure}[h]
\centering
\includegraphics[width=3.1in]{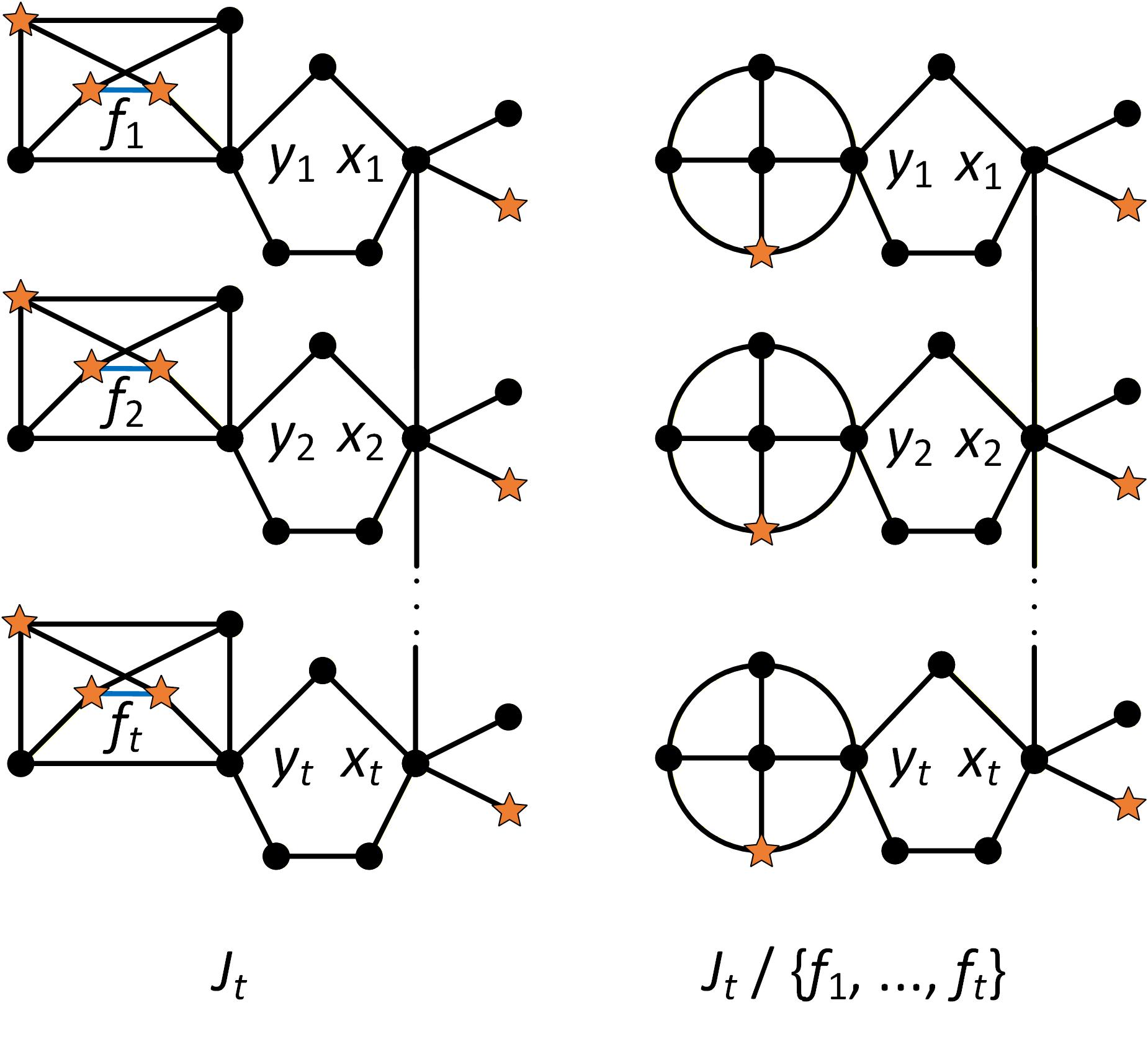}
\caption{An example to show that the bound in Theorem \ref{contractionminor} is sharp.  }
\label{fig10}
\end{figure}

The upper bound on the vertex split operation in Theorem \ref{contractionminor} is particularly significant. It shows that the complexity of the metric dimension grows slowly. Even though a vertex split may increase distances, it requires at most two additional locating vertices.   Consequently, a sequence of $t$ vertex splits requires at most
 $2t$ additional locating vertices.

Since simplification preserves metric dimension, Corollary \ref{contraction-lb} can be repeatedly applied, taking the simplification after each contraction. If $G/\{f_1,\dots,f_t\}$ is obtained from $G$ by performing $t$ successive edge-contractions, then
$$\mu(G/\{f_1,\dots,f_t\})\geq \mu(G)-2t.$$
Moreover, this bound is sharp, as shown by the example in Figure \ref{fig10}. However, the lower bound can become trivial on account of the subtraction.
\bigskip

%%%%%%%%%%%%%%%%%%%%%%%%%%%%%%%%%%%%%%%%%%%%%%%%%%
 \subsection{\bf No universal upper bound for the metric dimension of an edge-contraction}
$ $

\begin{figure}[h]
\centering
\includegraphics[width=4.1in]{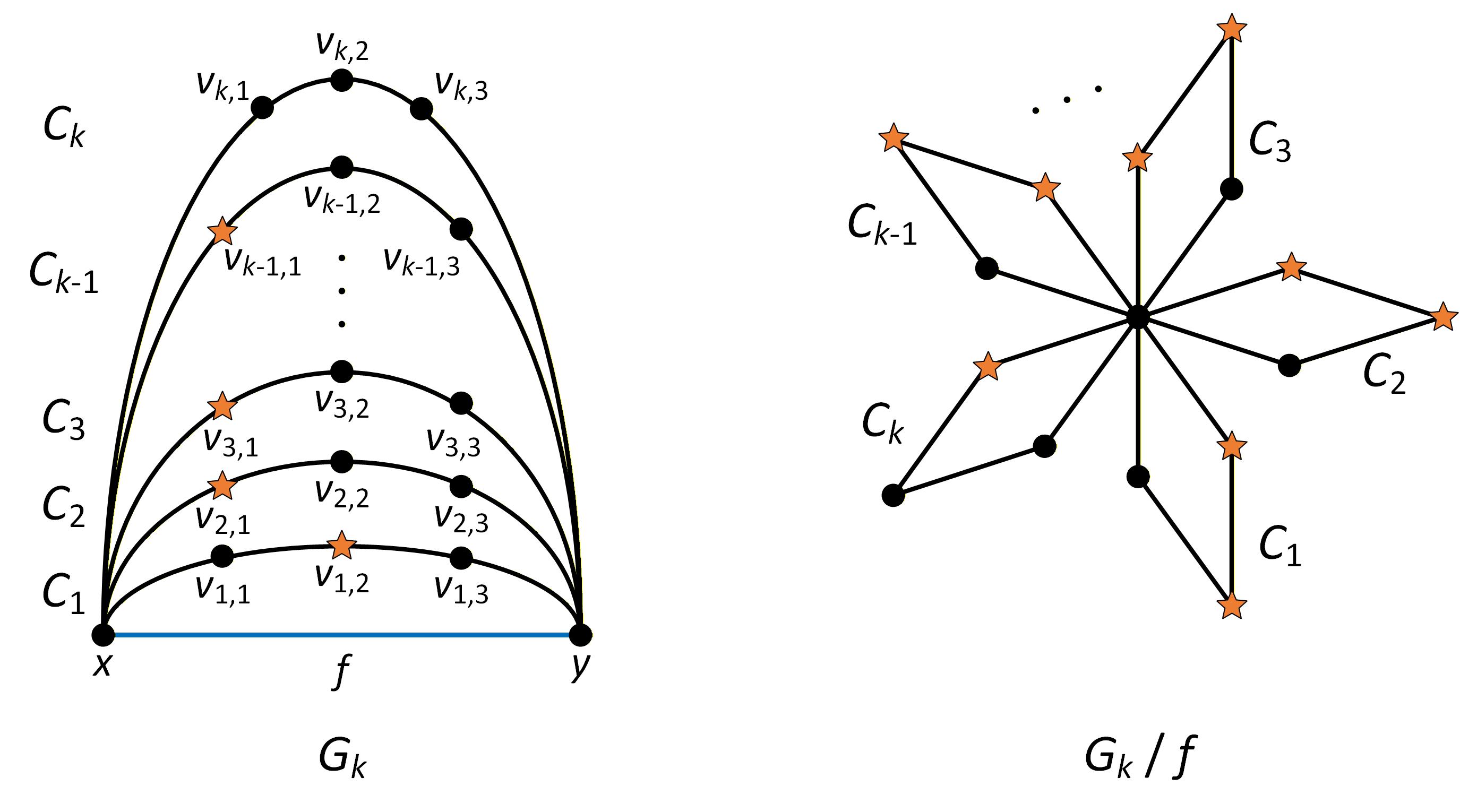}
\caption{The infinite families $G_k$ and $G_k/f$.}
\label{Gk}
\end{figure}

A cycle of even length is called an {\it even cycle} and a cycle of odd length is called an {\it odd cycle}. For $k\ge 4$, let $G_k$ be the graph  obtained by identifying one edge $f$ from each of  $k$ odd cycles of length 5 as shown in Figure \ref{Gk}. 

\begin{theorem}\label{lemma1} 
$\mu (G_k)=k-1.$
\end{theorem}
 \begin{proof}

If the internal vertices of two of the $x$--$y$ paths in $G_k$ contain no vertex of a locating
set $L$, then corresponding vertices on those two paths have identical distance vectors. Hence $L$ must contain an internal vertex from at least $k-1$ of the paths. Since these paths are internally vertex-disjoint,
$$\mu(G_k)\geq k-1.$$

To prove the reverse inequality, we must construct a locating set of size $k-1$. Let
$$L=\{v_{1,2}, v_{2,1},   \dots, v_{k-1, 1}\}.$$ These are the star-shaped vertices in $G_k$, shown in Figure \ref{Gk}. 
Order the coordinates in the distance vectors according to the vertices of $L$ as listed above. Observe from Figure \ref{Gk} that
$$d(x|L)=[2, 1\dots, 1] \qquad\text{and}\qquad d(y|L)=[2,\dots,2,2];$$
$$d(v_{1,1}|L)=[1, 2\dots, 2] \qquad\text{and}\qquad d(v_{1,3}|L)=[1, 3\dots, 3];$$
$$d(v_{k-1, 2}|L)=[4, 3, \dots, 3,1], \qquad\text{and}\qquad  d(v_{k-1,3}| L)=[3, 3, \dots,3, 2];$$  
$$d(v_{k,1}|L)=[3, 2, \dots,2], \qquad
d(v_{k,2}|L)=[4, 3, \dots, 3], \qquad\text{and}\qquad 
d(v_{k,3}|L)=[3, 3\dots, 3].$$
 
Additionally, for each $i\in\{2,\dots,k-2\}$, distance vector $d(v_{i, 2}|L)$ has  first coordinate  4, 
$i^{th}$  coordinate   $1$, and all other coordinates $3$. Likewise, $d(v_{i,3}|L)$ has  $i$th coordinate  $2$,  and all other coordinates are all $3$.
Thus for all $i\neq j$,
$$d(v_{i,2}\mid L)\neq d(v_{j,2}\mid L), \qquad
d(v_{i,3}\mid L)\neq d(v_{j,3}\mid L), \qquad\text{and}\qquad 
d(v_{i,2}\mid L)\neq d(v_{j,3}\mid L).$$
Therefore all vertices in $V(G_k)-L$ have distinct distance vectors with respect to $L$.
Since each vertex of $L$ is distinguished from every other vertex by the $0$ in its own
coordinate, $L$ is a locating set. Hence
$\mu(G_k) =k-1.$
 
\end{proof}

Next, consider the graph $G_k/f$, shown in Figure \ref{Gk}, obtained by  contracting edge $f$. Observe that $G_k/f$ may be viewed as a bouquet of $k$ cycles of length 4.  The metric dimension of $G_k/f$ can be obtained from a result by Iswadi, Baskoro, Salman, and Simanjuntak in \cite{Iswadi2010}.

\begin{theorem} \label{bouquet}  \cite{Iswadi2010} Let  $G_i$ be a bouquet of $i\ge 2$ cycles of which $j\ge 1$ cycles are even, and the rest are odd. Then   $\mu(G_i)=i+j-1$. 
\end{theorem}

\begin{corollary}\label{lemma2} 
$\mu (G_k/f)=2k-1.$
\end{corollary}

\begin{proof} Theorem \ref{bouquet} implies that $\mu(G_k/f)=k+k-1=2k-1.$ The star-shaped vertices shown in $G_k/f$ in Figure \ref{Gk} form a locating set of minimum size.  
\end{proof}

The next theorem is the main result of this subsection.

\begin{theorem} {\label{contraction-ub}}
There is no constant $c$ such that the inequality $\mu(G/f) \le  \mu(G)+c$ holds for all graphs.
\end{theorem}
 
\begin{proof}  Theorem \ref{lemma1} and Corollary \ref{lemma2} imply that  $$\mu(G_k/f)-\mu(G_k)=(2k-1)-(k-1)=k.$$ Consequently, $\mu(G_k/f)-\mu(G_k)$  is unbounded as $k\to\infty$.  
\end{proof}

The next result follows immediately from Theorem \ref{contraction-ub}.

\begin{corollary}{\label{vertexsplit-lb}} 
There is no constant $c$ such that the inequality $\mu(G\circ f)\ge \mu(G)+c$ holds for all graphs $G$.
\end{corollary}

 \bigskip

 \subsection{An interesting example}
$ $
 
We close this section with a useful example that serves multiple purposes. In 2022, Mashkaria, Odor, and Thiran \cite{MashkariaOdorThiran2022} constructed a family of graphs  $D_k$ to show that $\mu(D_k)$ can increase exponentially as compared with $\mu(D_k\backslash e)$. For $k\ge 3$, begin with the star $K_{1,k}$ with center $x$ and leaves $\{v_1,\dots,v_k\}$ which form level 0.  
For each non-empty subset   $S \subseteq \{v_1,\dots,v_k\}$, create a vertex at level 1 adjacent exactly to the vertices in $S$. There are $2^k-1$ non-empty subsets of  $ \{v_1,\dots,v_k\}$.  Thus there are $2^k-1$ vertices at level 1.

\begin{figure}[h]
\centering
\includegraphics[width=6.3in]{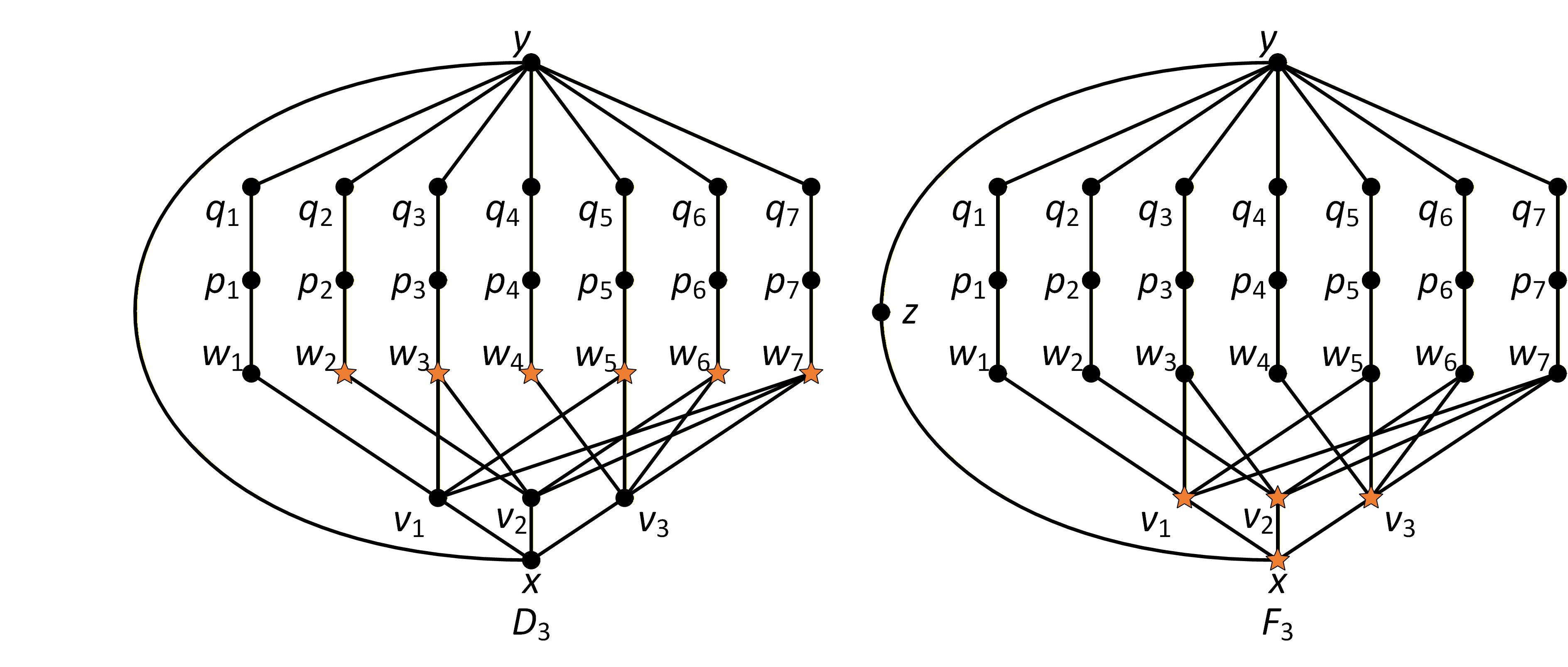}
\caption{The first member of the families $D_k$ and $F_k$, where $k\ge 3$.}
\label{DkFk}
\end{figure}

 Label the level 1 vertices $w_1, \dots , w_{2^k-1}.$
Then add a vertex $y$ and join each level 1 vertex to $y$ by a path of length $3$, calling vertices at levels 2 and 3 respectively, $p_1, \dots , p_{2^k-1}$ and $q_1, \dots , q_{2^k-1}.$
Finally, add edge $e=xy$. The resulting graph, $D_k$, has     $3\cdot 2^k+k-1$ vertices. 
The graph in Figure \ref{DkFk} is the first  member of this infinite family. The star-shaped vertices form a locating set for $D_3$.

\begin{theorem} \label{Mash} \cite{MashkariaOdorThiran2022} $\mu (D_k)-\mu(D_k\backslash e)$ is  exponentially large.
\end{theorem}

To prove Theorem \ref{Mash}, the authors proved that  
$$\mu(D_k)\ge  2^k-2 \qquad \text{and} \qquad \mu(D_k\backslash e)\le k+1$$ and concluded that 
$\mu(D_k)-\mu(D_k\backslash e)$ is exponentially large.   Thus deleting an edge can cause an exponentially large drop in the metric dimension. 

We modify  $D_k$ by subdividing edge $xy$ and placing vertex $z$ on it to obtain $F_k$. Figure \ref{DkFk} displays $F_3$.  Note that subdividing edge $xy$ to obtain $F_k$ is equivalent to splitting the vertex $x$ into the adjacent vertices $x$ and $z$.

\begin{theorem} $\mu (D_k)-\mu(F_k)$ is  exponentially large.
\end{theorem}

\begin{proof}
To prove this theorem it suffices to show that $\mu(F_k)\le k+1$, since
$\mu(D_k)\ge 2^k-2$ by Theorem \ref{Mash}. Let  $$L=\{x,v_1,\dots,v_k\}.$$ 
For each nonempty subset $S\subseteq \{1,\dots,k\}$, let $w_S$ be the unique level 1 vertex adjacent exactly to the vertices $v_i$ with $i\in S$, and let $p_S,q_S$ be the vertices on the path
$w_S-p_S-q_S-y.$
Order the coordinates in the distance vectors according to the vertices of $L$ as listed above. Then
$$d(z|L)=[1,2,\dots,2] \qquad\text{and}\qquad d(y|L)=[2,3,\dots,3].$$
Moreover, for each nonempty $S\subseteq \{1,\dots,k\}$,
$$d(w_S,x)=2,\qquad d(p_S,x)=3,\qquad d(q_S,x)=3,$$
and for each $i\in \{1,\dots,k\}$,
\[
d(w_S,v_i)=
\begin{cases}
1,& i\in S,\\
3,& i\notin S,
\end{cases}
\qquad
d(p_S,v_i)=
\begin{cases}
2,& i\in S,\\
4,& i\notin S,
\end{cases}
\qquad
d(q_S,v_i)=
\begin{cases}
3,& i\in S,\\
4,& i\notin S.
\end{cases}
\]
Thus for vertices on any one of the levels $1,2,3$, the last $k$ coordinates determine exactly which subset $S$ corresponds to that vertex, so distinct vertices on the same level have distinct distance vectors. 

Vertices on different levels also have distinct distance vectors since vertices on level 1 are distinguished from vertices on level 2 and 3 by their distance to $x$, and vertices on level 2 are distinguished from vertices on level 3 since $S\neq \varnothing$. 

Finally, the vectors for $z$ and $y$ are distinct from all of these.
Hence all vertices in $V(F_k)-L$ have distinct distance vectors with respect to $L$. Since each vertex of $L$ is distinguished from every other vertex by the $0$ in its own coordinate, $L$ is a locating set of $F_k$. Therefore
$$\mu(F_k)\le |L|=k+1.$$
\end{proof}

\subsection{Concluding remarks and next steps}
$ $

In closing, it is helpful to view these results through the behavior of distance vectors. Since each coordinate of a distance vector is bounded above by the diameter of the graph, the diameter constrains the set of possible representations of vertices with respect to a locating set. Operations such as vertex splitting and edge-deletion can only preserve or increase distances, and hence may enlarge the diameter. This creates a wider range of possible distance vectors, making it less likely that distinct vertices have identical representations. This helps explain why the location number remains bounded above under these operations and may even decrease. 

In contrast, edge addition and edge-contraction can only preserve or decrease distances, thereby potentially reducing the diameter and compressing the set of available distance vectors. As a result, distinct vertices are more likely to become indistinguishable, and larger locating sets may be required. This clarifies the asymmetry between these graph operations and provides useful intuition for the bounds proved in this paper.

Finally, it was noted in  \cite{MashkariaOdorThiran2022} that such examples causing a precipitous rise or drop are rare. It   is therefore worth obtaining conditions under which the  extreme bounds are controlled.
%%%%%%%%%%%%%%%%%%%%%%%%%%%%%%%%%%%%%%%%%%%%%%
 
\section{\bf On diameter 2 graphs}

The absence of a universal additive upper bound does not preclude strong bounds on restricted classes of graphs. In fact, Eroh, Kang, and Yi proved that if $T$ is a tree and $u,v$ are non-adjacent vertices, then
$$\mu(T)-2\leq \mu(T+uv)\leq \mu(T)+1.$$
Thus edge addition admits a universal additive upper bound of $1$ on the entire class of trees. Since adding an edge to a tree produces a unicyclic graph, this result may also be viewed as a comparison between the location number of a unicyclic graph and that of a spanning tree obtained by deleting an edge from its unique cycle.

The metric dimension of unicyclic graphs has subsequently been studied in considerable detail. Sedlar and Skrekovski showed that the metric dimension of a unicyclic graph is one of two consecutive values determined by its branching structure and the placement of the branches around its unique cycle, and later gave a structural characterization determining which of the two values occurs  \cite{Sed2021}, \cite{Sed2022}.

These results suggest that although edge addition is uncontrolled in general, substantial control may emerge when the underlying graph has additional structure.  

 \subsection{Problem pairs and how to repair them}
$ $
 
The following two straightforward lemmas capture a way of obtaining an additive upper bound for the metric dimension of an edge addition.  

\begin{lemma}[Problem Pairs Lemma]\label{problempairslemma}
Let $G$ be a connected graph, and let $$V(G)=X_1\cup\cdots\cup X_t$$ be a partition of $V(G)$. If $L\subset V(G)$ distinguishes every pair of vertices of $X_i$, where  $i\in\{1,\dots,t\}$,  then every pair of  vertices not distinguished by $L$ lies in distinct parts of the partition.
\end{lemma}

\begin{proof}
Let $x,y\in V(G)$ be a pair of vertices not distinguished by $L$. Suppose, if possible, $x$ and $y$ belong to the same part $X_i$ for some $i\in\{1,\dots,t\}$. By hypothesis, $L$ distinguishes every pair of  vertices in $X_i$, so $L$ distinguishes $x$ and $y$; a contradiction. Therefore, $x$ and $y$ lie in distinct parts of the partition.
\end{proof}

%%%%%%%%%%%%%%%%%%%%%%%%%%%%%%

\begin{lemma}[Repair Lemma]\label{repairlemma}
Let $G$ be a connected graph, and let $R,S\subseteq V(G)$. Suppose that every pair of distinct vertices of $G$ that is not
distinguished by $R$ is distinguished by some vertex of $S$. Then $R\cup S$ is a locating set of $G$. 
\end{lemma}

\begin{proof}
Let $x,y\in V(G)$ be distinct. If $R$ distinguishes $x$ and $y$, then $R\cup S$ also distinguishes them. Otherwise, by hypothesis, there exists $s\in S$ such that $d(x,s)\neq d(y,s).$ Since $s\in R\cup S$, the set $R\cup S$ distinguishes $x$ and $y$. Thus $R\cup S$ distinguishes every pair of distinct vertices, and hence is a
locating set of $G$. 
\end{proof}

Observe that under the hypothesis of Lemma \ref{repairlemma}
$$\mu(G)\leq |R\cup S|\leq |R|+|S|,$$
and consequently,
$$\mu(G)\leq |R|+|S|.$$

The next result treats the case when the only pairwise distance that changes is the distance
between $u$ and $v$. Consequently, if a locating set avoids both end vertices of an edge $e=uv$, none of its locating vectors changes; if it contains both end vertices, the end vertices distinguish all pairs involving them; and if it contains exactly one end vertex, only the other endpoint can occur in a newly indistinguishable pair. In this last case, Lemma \ref{problempairslemma} localizes every possible failure at that endpoint, and Lemma \ref{repairlemma} repairs all such failures by adjoining it.

\begin{theorem}\label{perturbationtheorem}
Let $G$ and $H$ be connected graphs on a common vertex set $V$ and let $u,v$ be distinct vertices such that
$d_H(x,y)=d_G(x,y)$ for every pair of distinct vertices $\{x,y\}\neq \{u, v\}$. Let $L$ be a locating set of $G$ or of $H$.
\begin{itemize}
\item[(i)] If $|L\cap\{u,v\}|\in\{0,2\}$, then $L$ is a locating set of the other graph;
\item[(ii)] If $|L\cap\{u,v\}|=1$, then adjoining to $L$ the vertex of $\{u,v\}$ not in $L$ produces a locating set of the other graph; and
\item [(iii)]  $|\mu(G)-\mu(H)|\leq 1.$
\end{itemize}
Moreover, if each of $G$ and $H$ has a minimum locating set whose intersection with $\{u,v\}$ has size $0$ or $2$, then $\mu(G)=\mu(H).$
\end{theorem}
 
\begin{proof}
The hypothesis is symmetric in $G$ and $H$, so it suffices to assume that $L$ is a locating set of $G$ and prove the corresponding statements for $H$.

\begin{enumerate}
\item [(i)] Suppose $L\cap\{u,v\}=\varnothing$. Then for every $x\in V$ and
every $\ell\in L$ we have $\{x,\ell\}\neq\{u,v\}$, since $\ell\notin\{u,v\}$.
By hypothesis, $d_H(x,\ell)=d_G(x,\ell)$, and therefore $d_H(x\mid L)=d_G(x\mid L)$ for every $x\in V$. Since $L$ is a locating set of $G$, these vectors
are pairwise distinct, so $L$ is a locating set of $H$.

Now, suppose $\{u,v\}\subseteq L$. Then every pair of distinct vertices containing $u$ is distinguished by $u$, and every pair containing $v$ is distinguished by $v$.  If $x,y\in V-\{u,v\}$ are distinct, then all coordinates of $x$ and $y$
with respect to $L$ are unchanged. Thus $L$ distinguishes $x$ and $y$ in $H$. Therefore $L$ is a locating set of $H$.
 
  \item[(ii)] Suppose $|L\cap\{u,v\}|=1$. By symmetry, let $u\in L$ and $v\notin L$. For every $x\in V-\{v\}$ and every $\ell\in L$, either $x=\ell$, in which case $d_H(x,\ell)=0=d_G(x,\ell),$ or $\{x,\ell\}\neq\{u,v\}$. Hence $d_H(x\mid L)=d_G(x\mid L)$ for every $x\in V-\{v\}$. Since $L$ is a locating set of $G$, it distinguishes in $H$ every pair of distinct vertices of $V-\{v\}$.

Apply Lemma~\ref{problempairslemma} to the partition $V=(V-\{v\})\cup\{v\}.$ Every pair not distinguished by $L$ in $H$ therefore contains $v$. Since $v$ distinguishes itself from every other vertex, Lemma~\ref{repairlemma}, applied with $R=L$ and $S=\{v\}$, shows that $L\cup\{v\}$ is a locating set of $H$.

\item [(iii)] Let $L$ be a minimum locating set of $G$. By (i) and (ii), $H$ has a locating set of size at most $|L|+1$, so $\mu(H)\leq\mu(G)+1$. Exchanging the roles of $G$ and $H$ gives $\mu(G)\leq\mu(H)+1$.
Therefore $|\mu(G)-\mu(H)|\leq 1.$

\end{enumerate}
 
Finally, suppose that each of $G$ and $H$ has a minimum locating set whose intersection with $\{u,v\}$ has size $0$ or $2$. Applying  (i) to a minimum locating set of $G$ gives $\mu(H)\leq\mu(G),$ and applying it to a minimum locating set of $H$ gives $\mu(G)\leq\mu(H).$ Hence $\mu(G)=\mu(H).$
\end{proof}

\subsection{\bf  Distance structure in diameter 2 graphs}
$ $
 
Let $G$ be a graph of  diameter 2 and let $x$ and $y$ be two distinct vertices. Then 
$$d_G(x,y)=
\begin{cases}
1,&xy\in E(G),\\
2,&xy\notin E(G).
\end{cases}$$
For any $L\subseteq V(G)$ and $x\in V(G)-L$, the distance vector $d_G(x\mid L)$ records precisely the adjacency pattern of $x$ on $L$.
Consequently, for distinct $x,y\in V(G)-L$,
$$d_G(x\mid L)=d_G(y\mid L) \quad \Longleftrightarrow \quad N_G(x)\cap L=N_G(y)\cap L.$$
Thus $L$ is a locating set precisely when the vertices outside $L$ have distinct neighborhoods within $L$. In this sense, metric dimension becomes an adjacency-separation problem.

\begin{theorem}  \label{diameterthresholds}
Let $G$ be a connected graph with $n\ge 3$ vertices such that $G\not \cong K_n$. Then $diam(G)\le 2$ if and only if, for every pair of non-adjacent vertices $u,v$, adding the edge $uv$ changes only the distance between $u$ and $v$. 
\end{theorem}

\begin{proof}
First, suppose $diam(G)\le 2$, let $u, v$ be a pair of non-adjacent vertices, and let $H=G+uv$. Since $u$ and $v$ are non-adjacent, $d_G(u,v)=2$ and $d_H(u,v)=1,$ hence the distances change. Let $x,y$ be distinct vertices with $\{x,y\}\neq\{u,v\}$. If
$xy\in E(G)$, then $$d_H(x,y)=1=d_G(x,y).$$
If $xy\notin E(G)$, then $xy\notin E(H)$, since $uv$  is the only edge added in forming $H$. Hence
$$2\leq d_H(x,y)\leq d_G(x,y)\leq 2,$$
and therefore $d_H(x,y)=d_G(x,y)=2$. Thus only the distance between $u$ and $v$ changes.

Conversely, suppose that $\operatorname{diam}(G)\geq 3$, and choose the first four vertices of a geodesic of length at least $3$,
$$x_0\text{--}x_1\text{--}x_2\text{--}x_3.$$
The vertices $x_0$ and $x_2$ are non-adjacent. After adding the edge
$x_0x_2$,
$$d_{G+x_0x_2}(x_0,x_3)\leq 2<3=d_G(x_0,x_3).$$
Thus adding an edge between a pair of non-adjacent vertices $x_0, x_2$ changes a distance other than the
distance between its endpoints. 
\end{proof}

%%%%%%%%%%%%%%%%%%%%%%%%%
 
\subsection{Sharp bounds on edge addition of a diameter 2 graph}

$ $

Although edge addition has no  universal upper bound for arbitrary graphs, the next result establishes that  its effect is controlled on the class of graphs with diameter   2.
 
\begin{theorem}\label{diam2}
Let $G$ be a connected graph of diameter $2$, let $u,v$ be non-adjacent vertices, and let $H=G+uv$. Then
$$\mu(G)-1  \leq  \mu(H)  \leq  \mu(G)+1.$$
Moreover, if $G$ has a minimum locating set $L$ with $|L\cap\{u,v\}|\in\{0,2\}$, then
$\mu(H)\leq \mu(G).$
All three inequalities are sharp.
\end{theorem}

\begin{proof}   
By Theorem \ref{diameterthresholds}, adding $uv$ changes only the distance between $u$ and $v$. The bounds therefore follow from Theorem~\ref{perturbationtheorem}.
 
For sharpness of the upper bound, let $G=P_3$ with end vertices $u$ and $v$. Then $G+uv=K_3$. Observe that $\mu(G)=1$ while $\mu(H)=2$.

For sharpness of the lower bound, let $G=K_{1,4}$ with center $c$ and leaves $u,v,a,b$, and let $H=G+uv$. The four leaves are pairwise twins, so $\mu(G)=3$. On the other hand, $\{u,a\}$ is a locating set of $H$, and since a single vertex cannot locate a five-vertex graph of diameter $2$, $\mu(H)=2=\mu(G)-1$.

For sharpness of the third bound, let $G=C_5$ with vertices $w_1,\dots,w_5$ in cyclic order, and let $u=w_1$ and $v=w_3$. Then $L=\{w_4,w_5\}$ is a minimum locating set of $G$ avoiding $\{u,v\}$, since $\mu(C_5)=2$ and any two adjacent vertices of $C_5$ form a locating set. By the conditional bound already proved, $\mu(H)\leq\mu(G)=2$. Since $H=C_5+uv$ is not a path, $\mu(H)\geq 2$. Hence $\mu(H)=2=\mu(G)$, and equality holds.
\end{proof}

%%%%%%%%%%%%%%%%%%%%%%%
\subsection {No such bound for contraction}
$ $

\begin{figure}[h]
\centering
\includegraphics[width=3in]{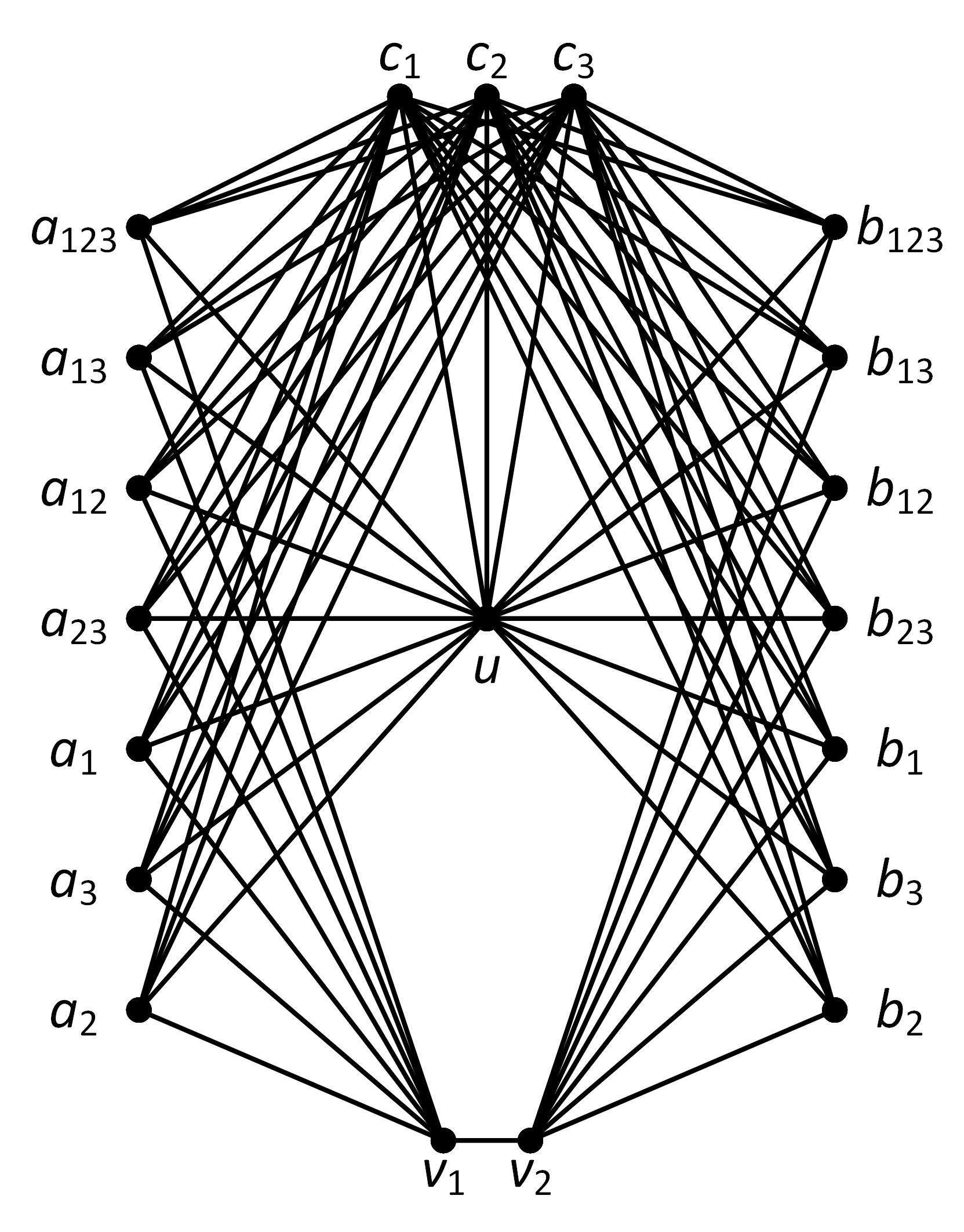}
\caption{The first members of the families $R_k$ and $R_k/e$, where $k\ge 3$.  }
\label{fig13}
\end{figure}

In sharp contrast to Theorem \ref{diam2}, in the case of contraction there is no additive upper bound even for diameter 2 graphs.
 For $k\ge 3$, let $R_k$ be the graph with vertex set
$$V(R_k)=\{u, v_1, v_2\}\cup\{\ell_1,\dots,\ell_k\}\cup\{a_S,b_S:\ \emptyset\neq S\subseteq\{1,\dots,k\}\}$$
and the following edges:
\begin{itemize}
\item $v_1v_2$, and $u\ell_i$ for each $i\in\{1,\dots,k\}$;
\item for each nonempty $S\subseteq\{1,\dots,k\}$, the edges $v_1a_S$, $ua_S$, $v_2b_S$ and $ub_S$;
\item for each nonempty $S\subseteq\{1,\dots,k\}$ and each $i\in S$, the edges $\ell_i a_S$ and $\ell_i b_S$.
\end{itemize}
Let $R_k/e$ be the graph obtained from $R_k$ by contracting the edge $e=v_1v_2$, and let $v$ denote the resulting vertex. Thus $v$ is adjacent to every $a_S$ and every $b_S$. Note that $R_k$ has $2^{k+1}+k+1$ vertices. The number of edges is
$$|E(R_k)| = 1 + k + 4(2^k-1) + 2\sum_{\emptyset\neq S\subseteq\{1,\dots,k\}}|S| = (k+4)2^k + k - 3.$$
Figure \ref{fig13} displays $R_3$. The graph $R_3/e$ is obtained by contracting the edge $e=v_1v_2$. We will prove that $\mu(R_k)\le k+2$ and $\mu(R_k/e)\ge 2^k-1$. Thus contracting an edge in $R_k$ causes an exponential rise in the metric dimension.

\begin{lemma}\label{newlemma1} For $k\ge 3$, $diam(R_k)=\operatorname{diam}(R_k/e)=2$.
\end{lemma}

\begin{proof}
Since $R_k$ is not the complete graph, $diam(R_k)\ge 2$. To show that $diam(R_k)\le 2$, it suffices to show that any two nonadjacent vertices of $R_k$ have a common neighbour. Let $S,T\subseteq\{1,\dots,k\}$ be nonempty and let $i,j\in\{1,\dots,k\}$. Then
\begin{itemize}
\item $a_S$ and $a_T$ are adjacent to $v_1$, and $b_S$ and $b_T$ are adjacent to $v_2$;
\item $a_S$ and $b_T$, the vertices $\ell_i$ and $\ell_j$, and $\ell_i$ and any $a_S$ or $b_S$ with $i\notin S$  are all adjacent to $u$;
\item $v_1$ and $\ell_i$ are adjacent to $a_{\{i\}}$, and $v_2$ and $\ell_i$ are adjacent to $b_{\{i\}}$;
\item $v_1$ and $u$ are adjacent to $a_S$, and $v_2$ and $u$ are adjacent to $b_S$;
\item $v_1$ and $b_S$ are adjacent to $v_2$, and $v_2$ and $a_S$ are adjacent to $v_1$.
\end{itemize}
Every other pair of vertices is adjacent. Hence $diam(R_k)=2$. Contracting an edge does not increase distance, so $diam(R_k/e)\le 2$. Since $u$ and $v$ are not adjacent, $diam(R_k/e)=2$.
\end{proof}

\begin{lemma}\label{newlemma2} For $k\ge 3$, $\mu(R_k)\le k+2$ and $\mu(R_k/e) \ge 2^k-1.$
\end{lemma}
\begin{proof}
Let $L=\{\ell_1,\dots,\ell_k,v_1,v_2\}$. For $z\notin L$, the pair $(d(z,v_1),d(z,v_2))$ is $(1,2)$ if $z=a_S$, $(2,1)$ if $z=b_S$, and $(2,2)$ if $z=u$. For $z\in\{a_S,b_S\}$, $d(z,\ell_i)=1$ if $i\in S$ and $2$ otherwise, so the $\ell$-coordinates determine $S$. Therefore the vertices outside $L$ have distinct distance vectors with respect to $L$. We may conclude that $L$ is a locating set and $\mu(R_k)\le k+2$.

Finally, for each non-empty $S\subseteq\{1,\dots,k\}$, $a_S$ and $b_S$ are twins in $R_k/e$.  Since every locating set contains at least one vertex from each pair of twins, and there are $2^k-1$ disjoint pairs $\{a_S,b_S\}$, $\mu(R_k/e)\ge 2^k-1$.
\end{proof}

The next theorem follows from Lemmas \ref{newlemma1} and \ref{newlemma2}. 

\begin{theorem}
For $k\ge 3$, let $e=v_1v_2$. Then $R_k$ and $R_k/e$ both have diameter $2$, $\mu(R_k)\le k+2$, and $\mu(R_k/e)\ge 2^k-1$. In particular, $\mu(R_k/e)-\mu(R_k)\ge 2^k-k-3$.
\end{theorem}

Although not needed for this paper, it can be shown   that a minimum size locating set for $R_k$, where $k\ge 3$, is  
$$L=\{\ell_1, \dots, \ell _k, v_1, v_2\}$$
 and a minimum size locating set for $R_k/e$ is 
$$L'=\{\ell_1,\dots,\ell_k\}\cup \{a_S:\ \emptyset\neq S\subseteq\{1,\dots,k\}\}.$$
Therefore, for   $k\ge 3$, $\mu(R_k)= k+2$ and $\mu(R_k/e) = 2^k-1+k.$

  \subsection{Concluding remarks}

$ $

The results of this paper reveal a fundamental asymmetry in the behavior of metric dimension under graph operations. Edge deletion and vertex splitting admit universal additive upper bounds, whereas their inverse operations, edge addition and edge contraction, can produce arbitrarily large increases in the metric dimension.

Nevertheless, these unbounded increases do not preclude stronger results for restricted classes of graphs. In particular, we have shown that adding an edge to a graph of diameter $2$ changes
its metric dimension by at most $1$. The bound is sharp in both directions.  However, diameter 2 graphs are not well-behaved for contraction, making the asymmetry between deletions and contractions more prominent. 

In subsequent work we will explore more techniques for taming the bounds on metric dimension for deletions and contractions.

%%%%%%%%%%%%%%%%%%%%%%%%%%%%%%%%%

Declarations:  

The authors declare that no grants supported the preparation of this paper. 

The authors have no relevant financial or non-financial interests to disclose. 

There is no data to declare.

All authors contributed to this paper.

%%%%%%%%%%%%%%%%%%%%%%%%%%%%%%%%%%%%%%%%%%%%%%%%%%%


\begin{thebibliography}{999}
 
 
\bibitem{Chartrand2000} G. Chartrand, L. Eroh, M. A. Johnson, and O. R. Oellermann (2000). Resolvability in graphs and the metric dimension of a graph, {\it Discrete Applied Mathematics}  {\bf 105 (1–3)}, 99--113.


\bibitem{BaileyCameron2011} R. F. Bailey and P. J. Cameron  (2011). Base size, metric dimension and other invariants of groups and graphs. {\it Bulletin of the London Mathematical Society}, {\bf 43(2)}, 209--242.

\bibitem{BlassHarary1979} A. Blass and F. Harary, Properties of almost all graphs and complexes,
\emph{J. Graph Theory} \textbf{3} (1979), 225--240.

\bibitem{Diaz2017}  J. Diaz, O. Pottonen, M. Serna, and E. J. van Leeuwen (2017).
Complexity of metric dimension on planar graphs, {\it Journal of Computer and System Sciences}  {\bf 83(1)}, 132--158.

\bibitem{ErohFeitKangYi2015}
L. Eroh, P. Feit, C. X. Kang, and E. Yi (2015). The effect of vertex or edge deletion on the metric dimension of graphs, {\it  Journal of Combinatorics} {\bf6}(4), 433--444. 


\bibitem{ErohKangYi2017} L. Eroh, C. X. Kang, and E. Yi (2017). A comparison between the metric dimension and zero forcing number of trees and unicyclic graphs. {\it Acta Mathematica Sinica}, English Series, 33(6), 731--747.

\bibitem{GareyJohnson1979} M. R. Garey and D. S. Johnson (1979). {\it Computers and Intractability: A Guide to the Theory of NP-Completeness}, W.H. Freeman p. 204.

\bibitem{HararyMelter1976} F. Harary, and R. A. Melter (1976), On the metric dimension of a graph, {\it Ars Combinatoria} {\bf 2}, 191--195.

\bibitem{2010Hernando} C. Hernando, M. Mora, I. M. Pelayo, C. Seara, and D. R. Wood (2010). Extremal Graph Theory for Metric Dimension and Diameter, {\it Electronic Journal of Combinatorics}, {\bf 17}(1), R30.
 

\bibitem{Iswadi2010} H. Iswadi, E. T. Baskoro, A. N. M. Salman, and R. Simanjuntak (2010). The metric dimension of amalgamation of cycles, {\it Far East Journal of Mathematical Sciences} {\bf 41(1)}, 19--31.

\bibitem{Kaba2000} G. Kabatianski, V. Lebedev, and J. Thorpe (2000). The Mastermind game and the rigidity of the Hamming space, {\it Proceedings of the 2000 IEEE International Symposium on Information Theory}, Italy, p. 375.

\bibitem{Kingan2022}  S. R. Kingan (2022). {\it Graphs and Networks}, Wiley, Inc.

\bibitem{Khuller1996} S. Khuller, B. Raghavachari, and A. Rosenfeld  (1996). Landmarks in graphs, {\it Discrete Applied Mathematics} {\bf 70}, 217--229.

\bibitem{KleeLarman1981} V. Klee and D. Larman (1981). Diameters of random graphs, \emph{Canad. J. Math.} \textbf{33}, 618--640.
 
\bibitem{Kuziak2017}  D. Kuziak, J. A. Rodrıguez-Velazquez, and I. G. Yero (2017). Computing the metric dimension of a graph from primary subgraphs {\it Discussiones Mathematicae Graph Theory} 37, 273--293
 
\bibitem{MashkariaOdorThiran2022} S. Mashkaria, G. Ódor, P. Thiran (2022). On the robustness of the metric dimension of grid graphs to adding a single edge, {\it Discrete Applied Mathematics}, 316, 1--27.

\bibitem{MoonMoser1966} J. W. Moon and L. Moser (1966). Almost all $(0,1)$-matrices are primitive, \emph{Studia Sci. Math. Hungar.} \textbf{1}, 153--156.

\bibitem{Sebo2004} A. Sebö and E. Tannier (2004). On Metric Generators of Graphs, {\it Math. Oper. Res.} {\bf 29}, 383--393.

\bibitem{Sed2021}J. Sedlar  and R. Škrekovski  (2021). Bounds on metric dimensions of graphs with edge disjoint cycles. {\it Applied Mathematics and Computation}, 396, 125908.  

\bibitem{Sed2022} J. Sedlar and R. Škrekovski (2022). Vertex and edge metric dimensions of unicyclic graphs. {\it Discrete Applied Mathematics}, 314, 81–92.  

\bibitem{Tillquist2023}  R. C. Tillquist, R. M. Frongillo, and M. E. Lladser (2023). Getting the lay of the land in discrete space: A survey of metric dimension and its applications, {\it SIAM Review} {\bf 65(4)}  919--962.
 

\bibitem{Slater1975} P. J. Slater (1975). Leaves of Trees, {\it Congressus Numeratium} {\bf 14}, 549--559.

\end{thebibliography}
\end{document}